\documentclass[graybox]{svmult}
\usepackage{mathptmx}       
\usepackage{helvet}         
\usepackage{courier}        
\usepackage{type1cm}        
\usepackage{makeidx}         
\usepackage{graphicx}        
\usepackage{multicol}        
\usepackage[bottom]{footmisc}
\usepackage{tikz} 
\usepackage{hyperref}
\hypersetup{colorlinks=false}

\usepackage{url}

\usepackage{amsfonts}
\usepackage{amsmath}
\usepackage{amssymb}

\allowdisplaybreaks[2]

\newcommand{\Corr}{\operatorname{Corr}}
\newcommand{\R}{\mathbb{R}}
\newcommand{\N}{\mathbb{N}}
\newcommand{\C}{\mathbb{C}}
\newcommand{\md}{\mathrm{d}}
\newcommand{\Tr}{\operatorname{Tr}}
\newcommand{\bCov}{\operatorname{\boldsymbol{Cov}}}
\newcommand{\ii}[0]{\textrm{i}}
\newcommand{\bi}{\boldsymbol}
\newcommand{\supp}{\operatorname{supp}}
\newcommand{\range}{\operatorname{range}}
\newcommand{\Id}{\operatorname{Id}}

\spnewtheorem{assumption}{Assumption}{\bfseries}{\itshape}

\begin{document}

\title*{Uniqueness in Passive Imaging from Two-Surface Covariance Measurements}
\author{Bj\"orn M\"uller and Thorsten Hohage} 
\institute{Bj\"orn M\"uller \at Max Planck Institute for Solar System Research, G\"ottingen \at \email{muellerb@mps.mpg.de} 
\and Thorsten Hohage \at Institute for Numerical and Applied Mathematics, G\"ottingen }  

\maketitle

\abstract{
We consider a passive inverse problem for a time-harmonic wave equation driven by random sources with vanishing mean. 
From cross-covariance measurements on two distinct hypersurfaces, we seek to recover an unknown scalar potential.
Under a nondegeneracy condition on the exterior source covariance, we prove uniqueness and local stability. 
The key step is the construction of a nonlocal trace that eliminates the contribution of the unknown interior sources and shows that the covariance data uniquely determine the Dirichlet-to-Neumann map. 
This reduces the passive inverse problem to the classical Calder\'on problem. 
} 


\section{Forward and inverse problem}
\label{sec: forward problem}

Let $\Omega_0 \subset \Omega \subset \R^3$ be smooth and bounded domains.
We assume that the acoustic wavefield $\psi$ is excited by random sources $s$ with $\mathbb{E}[s]=0$ and finite second moments, according to
\begin{subequations}
\label{eq: differential operator}
\begin{align}
    \mathcal{L}_{q} \psi:=\left( -\Delta+q -k^2 \right) \psi&=s_{\omega} &&\mbox{in } \Omega,\\
    \partial_{\boldsymbol{n}} \psi &= B \psi &&\mbox{on } \partial \Omega\,.
\end{align}
\end{subequations}
Here, $q \in L^\infty(\Omega, \C)$ is the scalar potential, $k$ is the wavenumber satisfying $k^2 \in \R$, $\bi{n}$ is the outer normal on $\partial \Omega$, and $B \in L \left(H^{1/2}(\partial \Omega), H^{-1/2}(\partial \Omega) \right)$ represents some possibly nonlocal exterior boundary condition. 
We make the following assumption on the forward problem.
\begin{assumption}
\label{ass: unique well_posed}
Suppose that for some $B_0\in L\left(H^{1/2}(\partial\Omega),H^{-1/2}(\partial\Omega)\right)$ and some set of admissible parameters $q \in L^{\infty} (\Omega, \C)$, the following holds:
\begin{subequations}
\label{eqs:unique well_posed}
\begin{align}
    \label{eq: support constraint}
    &\supp(q) \subseteq \overline{\Omega_0} \\
    \label{eq:unique assPositivity}
    &\Im q \leq 0 && \text{in $\Omega$} \\
    \label{eq: strict positivity}
    &\Im(q) < 0 && \text{in $V \subseteq \Omega_0$ open} \\
    \label{eq: unique assImB}
    &\Im \int_{\partial\Omega} (B\zeta)\, \overline{\zeta}\,\md \bi{s} \geq 0 
    &&\mbox{for all }\zeta\in H^{1/2}(\partial\Omega)\\
    \label{eq:unique assB0}
    &\Re\int_{\partial\Omega} (B_0\zeta)\overline{\zeta}\,\md \bi{s} \leq 0 
    &&\mbox{for all }\zeta\in H^{1/2}(\partial\Omega)\\
    \label{eq: unique assBcompact}
    &B-B_0: H^{1/2}(\partial\Omega)\to H^{-1/2}(\partial\Omega)
    &&\text{is compact} \\
    \label{eq:surfaceterms}
    &\left\langle (B^{\top}-B) \psi,\ \phi \right\rangle_{\partial \Omega}=0 &&\mbox{for all }\psi, \phi \in H^{1/2}(\partial\Omega)\,.
\end{align}
\end{subequations}
\end{assumption}

As usual, the Sobolev spaces $H^s(\Omega)$ and $H^{-s}_0(\Omega)$ form a dual pair.
The space of admissible potentials satisfying \eqref{eq: support constraint}--\eqref{eq: strict positivity} is denoted by $\mathbb{X}$ in the following.
We have the following result on the unique solvability using a standard Fredholm argument as stated in \cite{Colton}.
\begin{proposition}
\label{prop: unique wellposed}
    Under Assumption~\ref{ass: unique well_posed}, the Problem~\eqref{eq: differential operator} is well posed in the sense that for all $s\in H^{-1}_0(\Omega)$ there exists a unique $\psi \in H^1(\Omega)$ satisfying \eqref{eq: differential operator} in the weak form, and $\psi$ depends continuously on $s$ with respect to these norms. 
\end{proposition}

Solutions to \eqref{eq: differential operator} may be written in the form
\begin{equation*}
    \psi=\mathcal{G}_{q} s=\int_{\Omega} G_{q}(\cdot, \boldsymbol{y}) s(\boldsymbol{y}) \, \md \boldsymbol{y},
\end{equation*}
where $G_q$ denotes the Green's function to \eqref{eq: differential operator} and $\mathcal{G}_q$ the corresponding volume potential operator.
Since $\mathbb{E}[s]=0$, we study the cross-correlation of solutions $\psi$ to the wave equation \eqref{eq: differential operator} between two points $\boldsymbol{r}_1, \boldsymbol{r}_2 \in \Gamma$ for independent samples $s_1, ..., s_N$
\begin{equation*}
    \Corr^{\Gamma \Gamma}(\boldsymbol{r}_1,\boldsymbol{r}_2):=\frac{1}{N} \sum_{k=1}^N \Tr_{\Gamma} \psi_k(\boldsymbol{r}_1) \cdot \overline{\Tr_{\Gamma} \psi_k(\boldsymbol{r}_2)},
\end{equation*}
where $\psi_k=\mathcal{G}_q s_k$ and $\Tr_{\Gamma} \psi:=\psi \vert_{\Gamma}$.
We assume that observations on two different hypersurfaces surrounding $\Omega_0$ are available, hence $\Gamma=\Gamma_a \cup \Gamma_b$ with $\Gamma_a=\partial \Omega_a$ and $\Gamma_b = \partial \Omega_b$.
In the following, we use the projection operator $P_{\tilde{\Omega}} \psi:=\psi \vert_{\tilde{\Omega}}$ for some $\tilde{\Omega} \subset \Omega$.
We have the following assumption on the source covariance:
\begin{assumption}
\label{ass: source model}
    The source covariance $\bCov[s]: H^1(\Omega) \to H_0^{-1}(\Omega)$ admits the decomposition $\bCov[s]= M_{S}+ P^{\ast}_{\Omega \setminus \overline{\Omega_a}} \bCov[s_{\rm{e}}^{\Omega \setminus \Omega_a}] P_{\Omega \setminus \overline{\Omega_a}}$, where $S \in L^{\infty}(\Omega_a, \R_{\geq 0})$, and $\bCov[s_{\rm{e}}^{\Omega \setminus \Omega_a}]$ is a priori known and Hilbert-Schmidt.
\end{assumption}
Since $M_S \in \operatorname{HS} \left( H^1(\Omega), H_0^{-1}(\Omega) \right)$ (see, \cite{Muellera}), it follows that $\bCov[s] \in \operatorname{HS} \left( H^1(\Omega), H_0^{-1}(\Omega) \right)$.
The cross-covariance $\mathbb{E} \left[ \Corr^{\Gamma \Gamma} \right]$ is the integral kernel of the covariance operator
\begin{equation*}
    \mathcal{C}^{\Gamma \Gamma}_{q, \bCov[s]}:=\Tr_{\Gamma} \mathcal{G}_{q} \bCov[s] \mathcal{G}_{q}^{\ast} \Tr_{\Gamma}^{\ast}\,.
\end{equation*}
Although this source model appears restrictive, it includes important applications (see Sect.~\ref{sec: application to helioseismology}).
The inverse parameter problem consists of determining $q \in \mathbb{X}$ from observations of $\mathcal{C}^{\Gamma \Gamma}_{q, \bCov[s]}$ in the presence of an unknown source strength $S \in L^{\infty}(\Omega, \R_{\geq 0})$.
A preliminary version of this uniqueness result appears in \cite{Muellerd} and a longer version in \cite{Muellerc}.
For notational simplicity, we use in the following $\tilde{Cov}[s_{\rm{e}}^{\Omega \setminus \Omega_a}]:=P^{\ast}_{\Omega \setminus \overline{\Omega_a}} \bCov[s_{\rm{e}}^{\Omega \setminus \Omega_a}] P_{\Omega \setminus \overline{\Omega_a}}$.

\section{Uniqueness}
\label{sec: uniqueness}

For $i \in \{a, b\}$, the exterior boundary value problem in $\Omega \setminus \overline{\Omega_i}$ takes the form
\begin{equation}
\label{eq: exterior boundary value problem}
\begin{cases}
    (-\Delta-k^2) u &=0, \quad \text{in } \Omega \setminus \overline{\Omega_i}, \\
    u &=g, \quad \text{on } \Gamma_i, \\
    \partial_{\bi{n}} u-Bu&=0, \quad \text{on } \partial \Omega\,.
\end{cases}
\end{equation}
We define the sets
\begin{equation*}
\begin{split}
    &\Sigma^{\text{ext}}_i:=\{k \in \C: k^2 \in \R, \text{\eqref{eq: exterior boundary value problem} has a unique solution for all $g \in H^{1/2}(\Gamma_i)$}\} \\
    &\Sigma^{\text{int}}_1:=\{k \in \C: \text{$k^2 \in \R$ is not a Dirichlet eigenvalue of $-\Delta$ in $\Omega_b \setminus \overline{\Omega_a}$}\}, \\
    &\Sigma^{\text{int}}_2:=\{k \in \C: \text{$k^2 \in \R$ is not a Dirichlet eigenvalue of $-\Delta$ in $\Omega_b$}\}\,.
\end{split}
\end{equation*}
We use the following assumption:
\begin{assumption}
\label{ass:Dirichleteigenvalues}
    The wave number $k \in \C$ satisfies $k \in \Sigma:=\Sigma^{\text{int}}_1 \cap \Sigma^{\text{int}}_2 \cap \Sigma^{\text{ext}}_a \cap \Sigma^{\text{ext}}_b$.
\end{assumption}
We define the solution operators
\begin{align}
    \mathcal{N}: H^{1/2}(\Gamma_a) &\to H^1(\Omega \setminus \overline{\Omega_a}), \quad g \mapsto u, \quad
    \begin{cases}
    (-\Delta-k^2) u=0, & \text{in } \Omega \setminus \overline{\Omega_a}, \\
    \partial_{\bi{n}} u=\overline{B} u, & \text{on } \partial \Omega,\\
    u=g & \text{on } \Gamma_a,
    \end{cases}
    \\
    \mathcal{M}: H^{1/2}(\Gamma_b) &\to H^1(\Omega \setminus \overline{\Omega_a}), \quad g \mapsto u=u_1 \chi_{\Omega \setminus \overline{\Omega_b}}+u_2 \chi_{\Omega_b \setminus \overline{\Omega_a}},
\end{align}
where $u_1 \in H^1(\Omega \setminus \overline{\Omega_b})$ and $u_2 \in H^1(\Omega_b \setminus \overline{\Omega_a})$ are the unique solutions to
\begin{equation*}
\begin{cases}
    (-\Delta-k^2) u_1&=0, \quad \mbox{in } \Omega \setminus \overline{\Omega_b}, \\
    \partial_{\bi{n}} u_1-\overline{B} u_1&=0, \quad \mbox{on } \partial\Omega, \\
    u_1&=g, \quad \mbox{on } \Gamma_b\,.
\end{cases}, \qquad
\begin{cases}
    (-\Delta-k^2) u_2&=0, \quad \mbox{in } \Omega_b \setminus \overline{\Omega_a}, \\
    u_2&=0, \quad \mbox{on } \Gamma_a, \\
    u_2&=g, \quad \mbox{on } \Gamma_b\,.
\end{cases}
\end{equation*}
In the following, we use the operator $\Lambda:=\mathcal{N}^{\ast} \bCov[s_{\rm{e}}^{\Omega \setminus \Omega_a}] \mathcal{M}: H^{1/2}(\Gamma_b) \to H^{-1/2}(\Gamma_a)$, which is independent of the choice $q \in \mathbb{X}$.

\begin{theorem}
\label{th: Gauge transformation}
    Suppose that $q_1, q_2 \in \mathbb{X}$ and $\overline{\range(\Lambda)}=H^{-1/2}(\Gamma_a)$.
    Let $\mathcal{C}^{\Gamma \Gamma}_{q_1, \bCov[s_1]}=\mathcal{C}^{\Gamma \Gamma}_{q_2, \bCov[s_2]}$, then we have the identity $q_1=q_2$.
\end{theorem} 

\textbf{Outline of the proof}
The single layer integral operators are defined by
\begin{equation}
\label{eq: interprete SLP}
    \mathcal{S}^{\Gamma_i \Gamma_j}_{q}: H^{-1/2}(\Gamma_j) \to H^{1/2}(\Gamma_i), \quad \mathcal{S}^{\Gamma_i \Gamma_j}_{q}:=\Tr_{\Gamma_i} \mathcal{G}_{q} \Tr_{\Gamma_j}^{\ast},
\end{equation}
where $i, j \in \{a, b\}$.
Furthermore, we define the Dirichlet-to-Neumann map by
\begin{equation*}
    \Lambda^{\Gamma_i}_{q}: H^{1/2}(\Gamma_i) \to H^{-1/2}(\Gamma_i),  \quad \Lambda^{\Gamma_i}_{q} f:=\partial^{\Gamma_i}_{\bi{n}, -} u,
\end{equation*}
where $u \in H^1(\Omega_i)$ is the unique solution to $\mathcal{L}_{q} u=0$ with $u \vert_{\Gamma_i}=f$, $i \in \{a, b\}$ and the minus index means the normal derivative from the interior.
Furthermore, let $\Lambda^{\Gamma_i}_{\rm{e}}$ be the exterior Dirichlet-to-Neumann map, defined by
\begin{equation*}
    \Lambda^{\Gamma_i}_{\rm{e}}: H^{1/2}(\Gamma_i) \to H^{-1/2}(\Gamma_i),  \quad \Lambda^{\Gamma_i}_{\rm{e}} f:=\partial^{\Gamma_i}_{\bi{n}, +} u,
\end{equation*}
where $u \in H^1(\Omega \setminus \overline{\Omega_i})$ is the unique solution to $(-\Delta-k^2) u=0$ with $u \vert_{\Gamma_i}=f$ and $\partial_{\bi{n}} u=B u$ on $\partial \Omega$.
For $q \in \mathbb{X}$ and $k \in \Sigma$, the single layer integral operator $\mathcal{S}^{\Gamma_i \Gamma_i}_{q}: H^{-1/2}(\Gamma_i) \to H^{1/2}(\Gamma_i)$ for $i \in \{a, b \}$ is bounded invertible with the inverse 
\begin{equation}
\label{eq: inverse SLP}
    \left( \mathcal{S}^{\Gamma_i \Gamma_i}_{q} \right)^{-1}=\Lambda^{\Gamma_i}_{q} - \Lambda^{\Gamma_i}_{\rm{e}}\,.
\end{equation}
Based on this, the nonlocal trace
\begin{equation}
\label{eq: nonlocal trace}
    \mathcal{T}^{\ast}: H^{-1/2}(\Gamma_b) \to H^{-1}_0(\Omega), \quad \mathcal{T}^{\ast} \psi= \Tr_{\Gamma_a}^{\ast} \left(\overline{\mathcal{S}_{q_0}^{\Gamma_a \Gamma_a}}\right)^{-1} \overline{\mathcal{S}_{q_0}^{\Gamma_a \Gamma_b}} \psi-\Tr_{\Gamma_b}^{\ast} \psi
\end{equation}
is well-defined for some $q_0 \in \mathbb{X}$.
The nonlocal trace satisfies the following main property.
\begin{lemma}
\label{lem: Paq-lemma}
    Let $k \in \Sigma$.
    It yields $\left( \mathcal{G}^{\ast}_{q} \mathcal{T}^{\ast} \psi \right) \vert_{\Omega_a}=0$ for all $q \in \mathbb{X}$ and $\psi \in H^{-1/2}(\Gamma_b)$.
    Furthermore, we have the identity $\mathcal{G}^{\ast}_{q} \mathcal{T}^{\ast}=\mathcal{G}^{\ast}_{q_0} \mathcal{T}^{\ast}$ for all $q \in \mathbb{X}$.
\end{lemma}

\begin{proof}
    Let $\psi \in H^{-1/2}(\Gamma_b)$ and $\phi:=\mathcal{G}^{\ast}_{q_0} \mathcal{T}^{\ast} \psi$.
    By \eqref{eq: interprete SLP} and  \eqref{eq: nonlocal trace} we have $\Tr_{\Gamma_a} \mathcal{G}^{\ast}_{q_0} \mathcal{T}^{\ast} \psi=0$ for all $\psi \in H^{-1/2}(\Gamma_b)$. 
    Therefore, $\phi \vert_{\Omega_a}$ solves the Dirichlet problem in $\Omega_a$.
    By studying the imaginary part of the weak solution and applying \eqref{eq:unique assPositivity}, it follows that $\phi \vert_{\Omega_a}=0$.
    By applying a standard resolution equation, it follows for all $q \in \mathbb{X}$ and $\psi \in H^{-1/2}(\Gamma_b)$ the relation $\mathcal{G}^{\ast}_{q} \mathcal{T}^{\ast} \psi=\mathcal{G}^{\ast}_{q_0} \mathcal{T}^{\ast} \psi-\mathcal{G}^{\ast}_{q} M_{q-q_0}^{\ast} \mathcal{G}^{\ast}_{q_0} \mathcal{T}^{\ast} \psi=\mathcal{G}^{\ast}_{q_0} \mathcal{T}^{\ast} \psi$ since $\supp (q-q_0) \subseteq \overline{\Omega_0} \subset \Omega_a$.
\end{proof}

We use the following decomposition:
\begin{equation*}
    \left( \mathcal{G}_{q_1} \bCov[s_1] \mathcal{G}^{\ast}_{q_1} \right)-\left( \mathcal{G}_{q_2} \bCov[s_2] \mathcal{G}^{\ast}_{q_2} \right)=I_1+I_2+I_3+I_4,
\end{equation*}
where 
\begin{equation*}
\begin{split}
    &I_1:=\mathcal{G}_{q_2} \left( \tilde{\bCov}[s^{\Omega \setminus \Omega_a}_2]-\tilde{\bCov}[s^{\Omega \setminus \Omega_a}_1] \right) \mathcal{G}_{q_2}^{\ast}, \quad I_2:=\mathcal{G}_{q_2} \tilde{\bCov}[s^{\Omega \setminus \Omega_a}_1] \left( \mathcal{G}_{q_1}-\mathcal{G}_{q_2} \right)^{\ast}, \\
    &I_3:=\left( \mathcal{G}_{q_1}-\mathcal{G}_{q_2} \right) \tilde{\bCov}[s^{\Omega \setminus \Omega_a}_1]  \mathcal{G}^{\ast}_{q_1}, \quad I_4:= \left( \mathcal{G}_{q_1} M_{S_1} \mathcal{G}^{\ast}_{q_1} \right)-\left( \mathcal{G}_{q_2} M_{S_2} \mathcal{G}^{\ast}_{q_2} \right)\,.
\end{split}
\end{equation*}
It follows from Lemma~\ref{lem: Paq-lemma} that
\begin{equation}
\label{eq: identity second}
    \mathcal{T} \left( \mathcal{G}_{q_1} \bCov[s_1] \mathcal{G}^{\ast}_{q_1} - \mathcal{G}_{q_2} \bCov[s_2] \mathcal{G}^{\ast}_{q_2} \right) \Tr_{\Gamma_a}^{\ast}=\mathcal{T} I_2 \Tr_{\Gamma_a}^{\ast}\,.
\end{equation}

The main result is summarized in the following proposition:
\begin{proposition}
\label{prop: part 1}
    Suppose that $\mathcal{C}^{\Gamma_i \Gamma_j}_{q_1, \bCov[s_1]}=\mathcal{C}^{\Gamma_i \Gamma_j}_{q_2, \bCov[s_2]}$ for $i, j \in \{a, b\}$. 
    Then, we have the identity $\Lambda_{q_1}^{\Gamma_a}=\Lambda_{q_2}^{\Gamma_a}$.
\end{proposition}

\begin{proof}
    Let $\phi \in H^{-1/2}(\Gamma_a)$ and $\mathfrak{n}:=\left( \mathcal{G}_{q_1}-\mathcal{G}_{q_2} \right)^{\ast} \Tr_{\Gamma_a}^{\ast} \phi$. 
    By applying a standard resolution equation, it yields $\mathfrak{n} \vert_{\Omega \setminus \overline{\Omega_a}}=\mathcal{N} \Tr_{\Gamma_a} \mathfrak{n}$.
    By \eqref{eq: identity second} it follows that 
    \begin{equation*}
        0=\left\langle \bCov[s^{\Omega \setminus \Omega_a}_1] \mathcal{M} \psi,\ \mathfrak{n} \vert_{\Omega \setminus \overline{\Omega_a}} \right\rangle_{\Omega \setminus \overline{\Omega_a}}=\left\langle \Lambda \psi,\ \Tr_{\Gamma_a} \mathfrak{n} \right\rangle_{\Gamma_a}
    \end{equation*}
    for all $\psi \in H^{1/2}(\Gamma_b)$.
    Hence, by the dense range of $\Lambda$, it follows $\left( \mathcal{S}_{q_1}^{\Gamma_a \Gamma_a} \right)^{\ast}-\left( \mathcal{S}_{q_2}^{\Gamma_a \Gamma_a} \right)^{\ast}=\Tr_{\Gamma_a} \mathfrak{n}=0$.
    The claim follows from \eqref{eq: inverse SLP}.
\end{proof}
This reduction allows us to apply the uniqueness result for the multidimensional inverse boundary value problem for the Schr\"odinger equation at fixed energy due to Novikov~\cite{Novikov}, yielding $q_1=q_2$.



\section{Stability}
\label{sec: stability}

Under the additional assumption that $\Lambda$ is injective, we can formulate a stability result.
Since $\Lambda: H^{1/2}(\Gamma_b) \to H^{-1/2}(\Gamma_a)$ is compact, there exists a singular value decomposition of the form $\Lambda c_i=\lambda_i b^{\prime}_i$, where $\{ c_i \}_{i \in \N}$ is an orthonormal and complete basis of $H^{1/2}(\Gamma_b)$ and $\{ b^{\prime}_i \}_{i \in \N}$ is orthonormal in $H^{-1/2}(\Gamma_a)$ and by injectivity of $\Lambda$, the singular values $\left( \lambda_i \right)_{i \in \N}$ are nonzero.
We choose $\left( b_i \right)_{i \in \N}$ to be the Riesz-representation to $\left( b_i^{\prime} \right)_{i \in \N}$ in $H^{1/2}-H^{-1/2}$-duality.
Let $P_N$ be the projection onto the first $N$ basis functions $\left( b_i \right)_{i \in \N}$ defined by
\begin{equation*}
\begin{split}
    &P_N: H^{1/2}(\Gamma_a) \to H^{1/2}(\Gamma_a), \quad P_N \psi:=\sum_{i=1}^N b_i \langle b_i^{\prime}, \ \psi \rangle_{\Gamma_a}, \\
    &P^{\ast}_N: H^{-1/2}(\Gamma_a) \to H^{-1/2}(\Gamma_a), \quad P_N^{\ast} \psi:=\sum_{i=1}^N b^{\prime}_i \langle \psi, \ b_i \rangle_{\Gamma_a}\,.
\end{split}
\end{equation*}
We define the tail of the compact embedding by $\delta_N:=\Vert j^{\ast} (\Id-P^{\ast}_N) \Vert_{H^{3/2}(\Gamma_a) \to H^{1/2}(\Gamma_a)}$, where $j: H^{3/2}(\Gamma_a) \hookrightarrow H^{1/2}(\Gamma_a)$.
Furthermore, we introduce $E_{\lambda, N}(x):=\frac{2 \sqrt{N} x}{\inf_{i \leq N} \vert \lambda_i \vert}+ C_{\Lambda} \delta_N^2$ and $E_{\lambda}(x):=\inf_{N \in \N} E_{\lambda, N}(x)$, with some constant $C_{\Lambda}>0$. 
Due to the compactness of $j$ and the assumption $\overline{\range(\Lambda)}=H^{-1/2}(\Gamma_a)$, it follows $\delta_N \to 0$ for $N \to \infty$.
Therefore, it follows that $\lim_{x \to 0} E_{\lambda}(x)=0$ and $E_{\lambda}$ is strictly monotonically increasing.

\begin{theorem}
    \label{the: stability parameters}
    Suppose that $0 < s <\frac{3}{2}$, $\overline{\range(\Lambda)}=H^{-1/2}(\Gamma_a)$, $\Lambda$ injective and $q_1 \in \mathbb{X}$.
    There exist a neighborhood $U \subset \mathbb{X}$ of $q_1$ and constants $C_s>0$, $C_{\mathcal{T}}>0$, such that the following estimate holds for all $q_2 \in U$:
    \begin{equation*}
        \Vert q_1-q_2 \Vert_{H^{-s}(\Omega_0)} \leq C_{s} \vert \ln \left[ E_{\lambda} \left( C_{\mathcal{T}} \nu \right) \right] \vert^{-2s/3},
    \end{equation*}
    where $\nu:=\Vert \mathcal{C}^{\Gamma \Gamma}_{q_1, \bCov[s_1]}-\mathcal{C}^{\Gamma \Gamma}_{q_2, \bCov[s_2]} \Vert_{H^{-1/2}(\Gamma) \to H^{1/2}(\Gamma)}$.
\end{theorem}

\textbf{Outline of the proof}
By applying the nonlocal trace similar to the uniqueness theorem, there exists $C_{\mathcal{T}}>0$ for $q_1, q_2 \in \mathbb{X}$ with sufficiently small $\Vert q_1-q_2 \Vert_{L^{\infty}(\Omega_0)}$ such that
\begin{equation}
\label{eq: stability first}
    \nu \geq \frac{1}{C_{\mathcal{T}}} \left\Vert \left( \mathcal{S}_{q_1}^{\Gamma_a \Gamma_a} -\mathcal{S}_{q_2}^{\Gamma_a \Gamma_a} \right) \Lambda \right\Vert_{H^{1/2}(\Gamma_b) \to H^{1/2}(\Gamma_a)}\,.
\end{equation}
For notational simplicity, let $\mathcal{A}:=\mathcal{S}^{\Gamma_a \Gamma_a}_{q_1}-\mathcal{S}^{\Gamma_a \Gamma_a}_{q_2}$.
We decompose $\mathcal{A}=\mathcal{A} P^{\ast}_N+P_N \mathcal{A} (\Id-P^{\ast}_N)+(\Id-P_N) \mathcal{A} (\Id-P^{\ast}_N)$ and apply the estimates
\begin{equation*}
\begin{split}
    &\Vert \mathcal{A} P^{\ast}_N \Vert_{H^{-1/2}(\Gamma_a) \to H^{1/2}(\Gamma_a)} \leq \frac{\sqrt{N} \Vert \mathcal{A} \Lambda \Vert_{H^{1/2}(\Gamma_b) \to H^{1/2}(\Gamma_a)}}{\inf_{i \leq N} \vert \lambda_i \vert}, \\
    &\Vert P_N \mathcal{A} (\Id-P^{\ast}_N) \Vert_{H^{-1/2}(\Gamma_a) \to H^{1/2}(\Gamma_a)} \leq \frac{\sqrt{N} \Vert \mathcal{A} \Lambda \Vert_{H^{1/2}(\Gamma_b) \to H^{1/2}(\Gamma_a)}}{\inf_{i \leq N} \vert \lambda_i \vert}, \\
    & \Vert (\Id-P_N) \mathcal{A} (\Id-P^{\ast}_N) \Vert_{H^{-1/2}(\Gamma_a) \to H^{1/2}(\Gamma_a)} \leq C_{\Lambda} \delta_N^2
\end{split}
\end{equation*}
for some constant $C_{\Lambda}>0$ to achieve 
\begin{equation*}
    \Vert \mathcal{A} \Vert_{H^{-1/2}(\Gamma_a) \to H^{1/2}(\Gamma_a)} \leq E_{\lambda, N}(\Vert \mathcal{A} \Lambda \Vert_{H^{1/2}(\Gamma_b) \to H^{1/2}(\Gamma_a)})
\end{equation*}
After taking the minimum over $N \in \N$ and combining with \eqref{eq: stability first}, it follows
\begin{equation*}
    \Vert \mathcal{S}^{\Gamma_a \Gamma_a}_{q_1}-\mathcal{S}^{\Gamma_a \Gamma_a}_{q_2} \Vert_{H^{-1/2}(\Gamma_a) \to H^{1/2}(\Gamma_a)}  \leq E_{\lambda} \left( C_{\mathcal{T}} \nu \right)\,.
\end{equation*}
The theorem is finished by the logarithmic stability for the classical Calder\'on problem (e.g., \cite{Novikovb}).

Theorem~\ref{the: stability parameters} allows us to quantify the stability of the solution to the inverse problem against the data noise level by verifying a variational source condition.

\section{Nonuniqueness for single-layer observations}
\label{sec: nonuniqueness for single-layer observations}

Experimentally, the biggest challenge is measuring on two disjoint hypersurfaces, $\Gamma_a$ and $\Gamma_b$.
In this section, we assume measurements on a single hypersurface $\Gamma \subset \Omega \setminus \overline{\Omega_0}$.
First, we highlight that the source model can be simplified to $\bCov[s]=M_S+\Tr_{\Gamma}^{\ast} \bCov[s^{\Gamma}] \Tr_{\Gamma}$.
For simplicity, we study a rotationally invariant setting and denote the spherical harmonic potentials by $q(\boldsymbol{r})=\tilde{q}(\vert \boldsymbol{r} \vert)$.
\begin{theorem}
    \label{the: nonuniqueness nonlinear problem}
    Suppose that $q_1 \in \mathbb{X}$ and there exists $\mathfrak{q} \in L^{\infty}(\Omega_0)$ with $\Re \tilde{\mathfrak{q}}(R_{\partial \Omega_0}) < 0$ and differentiable at $R_{\partial \Omega_0}$ such that $\Re \left[ \overline{\mathcal{S}^{\Gamma \Gamma}_{q_1}} \left( \mathcal{S}^{\Gamma \Gamma}_{q_1} \right)^{\prime}(\mathfrak{q}) \right] >0$.
    Then, there exist $S_1, S_2 \in L^{\infty}(\Omega_0, \R_{>0})$, $q_2 \in \mathbb{X}$ and $\bCov[s^{\Gamma}]>0$, such that $\mathcal{C}^{\Gamma \Gamma}_{q_1, M_{S_1}+\Tr_{\Gamma}^{\ast} \bCov[s^{\Gamma}] \Tr_{\Gamma}}=\mathcal{C}^{\Gamma \Gamma}_{q_2, M_{S_2}+\Tr_{\Gamma}^{\ast} \bCov[s^{\Gamma}] \Tr_{\Gamma} }$.
\end{theorem}

\textbf{Outline of the proof}
First, we note that $\mathcal{C}^{\Gamma \Gamma}_{q, \Tr_{\Gamma}^{\ast} \bCov[s^{\Gamma}] \Tr_{\Gamma}} =\mathcal{S}^{\Gamma \Gamma}_{q} \bCov[s^{\Gamma}] \overline{\mathcal{S}^{\Gamma \Gamma}_{q}}$ for all $q \in \mathbb{X}$.
It follows that the condition $\mathcal{C}^{\Gamma \Gamma}_{q_2, M_{S_2}+\Tr_{\Gamma}^{\ast} \bCov[s^{\Gamma}] \Tr_{\Gamma} }=\mathcal{C}^{\Gamma \Gamma}_{q_1, M_{S_1}+\Tr_{\Gamma}^{\ast} \bCov[s^{\Gamma}] \Tr_{\Gamma} }$ can be transformed into the Lyapunov-like equation
\begin{equation}
\label{eq: Lyapunov}
    \bCov[s^{\Gamma}]-\mathcal{A} \bCov[s^{\Gamma}] \mathcal{A}^{\ast}= \tilde{\mathcal{C}},
\end{equation}
where $\mathcal{A}:=\left( \mathcal{S}^{\Gamma \Gamma}_{q_1} \right)^{-1} \mathcal{S}^{\Gamma \Gamma}_{q_2}$ and $\tilde{\mathcal{C}}:=\left( \mathcal{S}^{\Gamma \Gamma}_{q_1} \right)^{-1} \left( \mathcal{C}^{\Gamma \Gamma}_{q_2, M_{S_2}}-\mathcal{C}^{\Gamma \Gamma}_{q_1, M_{S_1}} \right) \left( \overline{\mathcal{S}^{\Gamma \Gamma}_{q_1}} \right)^{-1}$.
Let $\mathcal{A} e_i=a_i e_i$ be an eigenvalue decomposition of $\mathcal{A}$ and $c_{ij}:=\langle \tilde{\mathcal{C}} e_j, e_i \rangle$.
By choosing $q_2=q_1+t \mathfrak{q}$ for some sufficiently small $t>0$, it follows $\vert a_i \vert<1$ for all $i \in \N$.
The unique solution to \eqref{eq: Lyapunov} becomes $\bCov[s^{\Gamma}] \psi=\sum_{i, j=1}^{\infty} \bCov[s^{\Gamma}]_{ij} e_i \langle \psi, e_j \rangle$, where
\begin{equation*}
    \bCov[s^{\Gamma}]_{ij}=\left\langle \sum_{n=0}^{\infty} \mathcal{A}^n \tilde{\mathcal{C}} \left( \mathcal{A}^{\ast} \right)^n e_j, e_i \right\rangle=\sum_{n=0}^{\infty} a_i^n \overline{a_j}^n c_{ij}=\frac{c_{ij}}{1-a_i \overline{a_j}}\,.
\end{equation*}
By choosing $S_2 \geq S_1 \geq 0$ sufficiently large, we have $\tilde{\mathcal{C}}>0$ and therefore $\bCov[s^{\Gamma}]>0$.
In the spherically symmetric case, we can apply the asymptotic expansion of the Green's function to study the decay of the singular values and prove that $\bCov[s^{\Gamma}]$ is Hilbert-Schmidt.

The assumptions of Theorem~\ref{the: nonuniqueness nonlinear problem} are satisfied for $\partial \Omega_0=\Gamma$ or for $\vert \Im(q_1) \vert$ sufficiently small. 

\section{Imaginary part of the Green's function}
\label{sec: application to helioseismology}

One often assumes that $\mathcal{C}^{\Gamma \Gamma}_{q, \bCov[s]}=\frac{1}{2 \ii} \left[ \mathcal{S}_{q}^{\Gamma \Gamma}-\overline{\mathcal{S}_{q}^{\Gamma \Gamma}} \right]$, which is realized by the source covariance $\bCov[s]=M_{-\Im q}+\frac{1}{2 \ii}\Tr_{\partial \Omega}^{\ast} (B-B^{\ast}) \Tr_{\partial \Omega}$.
This source covariance is positive semidefinite by \eqref{eq:unique assPositivity} and \eqref{eq: unique assImB}.
By studying the adjoint operators, we observe $\overline{\range(\Tr_{\partial \Omega} \mathcal{M})}=\overline{\range(\Tr_{\partial \Omega} \mathcal{N})}=H^{1/2}(\partial \Omega)$.
Therefore, for $\Im(B)>0$, we have $\overline{\range(\Lambda)}=H^{-1/2}(\Gamma_a)$ and $\Lambda$ is injective.

Hence, by Theorem~\ref{th: Gauge transformation} and Theorem~\ref{the: stability parameters}, the knowledge of the imaginary part of the volume potential operator on two distinct hypersurfaces uniquely determines the potential, and locally yields a corresponding stability estimate.
In the rotationally invariant case where the boundary condition is given by a Dirichlet-to-Neumann map approximating the Sommerfeld condition with $k \in \R$, the asymptotic expansion of analytic solutions gives $\ln(\lambda_i)=-2 \ell \ln(\ell)+\mathcal{O} \left( \ell \right)$, where $\ell = \lfloor \sqrt{i} \rfloor$.
Consequently, there exist constants $C_1>0$ and $C_2 \in \R$, such that 
\begin{equation*}
    \Vert q_1-q_2 \Vert_{H^{-s}(\Omega_0)} \leq C_1 \left\vert \ln \left[ C_2-\ln(\nu) \right]  \right\vert^{-\frac{2s}{3}}\,.
\end{equation*}

\section{Conclusions}
\label{sec: conclusions}

We have established uniqueness and local stability for a passive inverse parameter problem from cross-covariance measurements on two distinct hypersurfaces. 
The key step is the construction of a nonlocal trace that eliminates the contribution of the unknown interior sources and allows us to recover the Dirichlet-to-Neumann map.
The inverse parameter problem can therefore be reduced to the classical Calder\'on problem, even though the strength of the interior random sources is unknown.
The use of two observation surfaces is essential to our approach, and the single-surface analysis indicates that this is not merely a technical requirement. 
In the future, we aim to use the same technique to study further passive imaging problems, such as inverse obstacle problems or the extension to more general source models.

\begin{acknowledgement}
    The authors acknowledge partial support from Deutsche Forschungsgemeinschaft (DFG, German Research Foundation) through SFB 1456/432680300 Mathematics of Experiment, project C04, as well as from European Research Council (ERC) Synergy Grant WHOLE SUN \# 810218.
\end{acknowledgement}



\end{document}